\documentclass[11pt,a4paper,reqno]{amsart}
\usepackage[T1]{fontenc}
\usepackage{lmodern}
\usepackage{xcolor}
\newif\ifcomparison
\comparisonfalse
\newenvironment{revision}{}{}
\definecolor{changeblue}{HTML}{174CA0}
\newcommand{\proposedchanges}{\ifcomparison\color{changeblue}\fi}
\newcommand{\originaltext}{\ifcomparison\color{black}\fi}
\usepackage{amssymb}
\usepackage{enumitem}
\usepackage[expansion=false]{microtype}
\usepackage[textwidth=155mm,textheight=235mm,centering,footskip=9mm]{geometry}
\usepackage[hidelinks,bookmarksnumbered,bookmarksdepth=1]{hyperref}
\hypersetup{
  pdftitle={\ifcomparison Working comparison with v14 - \fi Automaticity and gap criteria for algebraic continued fractions in positive characteristic},
  pdfauthor={Yining Hu and Nikita Kalinin},
  pdfkeywords={Algebraicity, automatic sequence, continued fraction, transcendence},
  pdflang={en}
}

\DeclareMathOperator{\ord}{ord}
\numberwithin{equation}{section}
\allowdisplaybreaks[1]
\theoremstyle{plain}
\newtheorem{thm}{Theorem}[section]
\newtheorem{coro}[thm]{Corollary}
\newtheorem{lem}[thm]{Lemma}
\newtheorem{prop}[thm]{Proposition}
\theoremstyle{definition}
\newtheorem{eg}{Example}

\title[Algebraic continued fractions]
{Automaticity and gap criteria for algebraic continued~fractions in positive characteristic}
\author[Y.~Hu]{Yining Hu}
\address[Yining Hu]{Institute for Advanced Study in Mathematics,\newline
Harbin Institute of Technology, Harbin, PR China}
\email{huyining@protonmail.com}
\author[N.~Kalinin]{Nikita Kalinin}
\address[Nikita Kalinin]{Mathematics with Computer Science Program,\newline
Guangdong Technion--Israel Institute of Technology,
Shantou, Guangdong 515063, PR China}
\email{nikita.kalinin@gtiit.edu.cn}
\date{}


\begin{document}
\lefthyphenmin=3
\righthyphenmin=3
\clubpenalty=10000
\widowpenalty=10000
\raggedbottom

\begin{abstract}
Let $\mathbb F_q$ be a finite field of characteristic $p$ and let
$\mathcal{A}=\{a_1,\ldots,a_d\}$, with $d\geq 2$, be
a finite set of algebraically independent indeterminates over $\mathbb F_q$.
We study continued fractions whose partial quotients belong to $\mathcal{A}$.
We prove that algebraicity over $\mathbb F_q(\mathcal{A})$ forces the sequence
of partial quotients to be $p$-automatic. We also establish two necessary
conditions on the gaps between successive occurrences of each letter
occurring infinitely often. The gaps have bounded averages, and the prime-to-$p$
parts of the corresponding distances take only finitely many values.
As an application, for distinct $a,b\in\mathcal{A}$, we prove that the continued
fraction defined by the word over $\{a,b\}$ in which $a$ occurs precisely at positions
$p^k$, $k\geq 0$, is transcendental over $\mathbb F_q(a,b)$.
Thus $p$-automaticity is necessary but not sufficient for algebraicity
in this setting. We also give a transcendence criterion for continued
fractions with polynomial partial quotients. From this we deduce that
the above continued fraction remains transcendental over $\mathbb F_p(X)$
whenever $a$ and $b$ are replaced by distinct nonconstant polynomials
in $\mathbb F_p[X]$.
\end{abstract}

\maketitle
\enlargethispage{2pt}

\section{Introduction}

\subsection{Motivation and overview}

The study of continued fractions of algebraic Laurent series in
positive characteristic began with the work of Baum and
Sweet~\cite{BaumSweet1976} in 1976. They exhibited a cubic Laurent
series over $\mathbb F_2$ whose partial quotients have bounded degree,
as well as algebraic examples with partial quotients of unbounded degree.
By comparison, the corresponding problem for real numbers has proved
remarkably difficult. For real algebraic numbers of degree at least
three, neither boundedness nor unboundedness of the partial quotients
has been established in a single case.
In every odd characteristic, Mills and Robbins~\cite{MillsRobbins1986}
subsequently constructed algebraic Laurent series of degree greater
than two with all partial quotients of degree one. Lasjaunias and
Yao~\cite{LasjauniasYao2015} extended these constructions to broad
families of hyperquadratic continued fractions with partial quotients
of degree one over finite fields of odd characteristic.

What regularity can one expect of the sequence of partial quotients
of an algebraic Laurent series? A natural point of comparison is Christol's
theorem, which characterizes algebraic power series over finite fields
in terms of finite automata.
For an integer $r\geq 2$, a sequence $(u_n)$ is called
\emph{$r$-automatic} if there exists a single finite automaton with
output that, for every index $n$, reads the base-$r$ expansion of $n$
and outputs $u_n$. We call the sequence \emph{automatic} if it is
$r$-automatic for some $r\geq 2$. Let $q$ be a power of a prime $p$.
Christol's theorem~\cite{Christol1979,CKMR1980} states that a series
in $\mathbb F_q[[x]]$ is algebraic over $\mathbb F_q(x)$ if and only
if its coefficient sequence is $p$-automatic. For background on
automatic sequences and their multidimensional generalizations, see
Allouche and Shallit~\cite{AlloucheShallit2003}.

Inspired by Christol's theorem, Mend\`es France asked whether
the partial quotients of an algebraic Laurent series over $\mathbb F_q$
necessarily form a $p$-automatic sequence whenever their degrees are
bounded~\mbox{\cite[p.~362]{Mkaouar1995}}.
Allouche~\cite{Allouche1988} and Allouche, B\'etr\'ema and
Shallit~\cite{ABS1989} established $p$-automaticity for several
of the examples of Mills and Robbins. The Baum--Sweet cubic itself,
however, provides a counterexample. Mkaouar~\cite{Mkaouar1995} proved
that its sequence of partial quotients is generated by a substitution
of nonconstant length and is not automatic in any integer base.
Lasjaunias and Yao~\cite{LasjauniasYao2016,LasjauniasYao2017} also
studied the automaticity of the leading coefficients of partial
quotients, obtaining several families of automatic sequences as well
as a nonautomatic example.

Here we see another contrast between the real case and the case
of positive characteristic. In positive
characteristic, an algebraic element of degree greater than two can
have automatic partial quotients. Over the reals,
Bugeaud~\cite{Bugeaud2013} proved that an irrational number with
automatic partial quotients is either quadratic or transcendental.
His proof builds on the combinatorial transcendence criteria of
Adamczewski and Bugeaud~\cite{AB2005}, which exploit repetitions in
the sequence of partial quotients. For expansions in integer bases,
Adamczewski and Bugeaud~\cite{AB2007} also proved that a real number with
an automatic digit sequence is either rational or transcendental.

We may also approach the problem in the opposite direction. In
characteristic $p$, are continued fractions with $p$-automatic
partial quotients always algebraic? The first author and Han~\cite{HuHan2022} investigated this
question for the Thue--Morse and period-doubling sequences in
characteristic two. They proved algebraicity for particular polynomial
choices of the two letters and formulated conjectures for the general
case. Bugeaud and Han~\cite{BugeaudHan2024} proved the Thue--Morse
conjecture, and the first author and Lasjaunias~\cite{HuLasjaunias2024}
proved the period-doubling conjecture.

To our knowledge, the Thue--Morse and period-doubling sequences were
the first examples for which every choice of two distinct nonconstant
polynomials over $\mathbb F_2$ yields a continued fraction of algebraic
degree four. This uniformity naturally suggests considering the
letters as algebraically independent indeterminates. Bugeaud and
Han~\cite[Sections~4 and~6.2]{BugeaudHan2024} already adopted this
point of view in their study of the Thue--Morse continued fraction
(see also~\cite[Remark~1.4]{HuLasjaunias2024} for the period-doubling
continued fraction). In this more general
setting, the first author constructed broader families of $2$-automatic
sequences defining algebraic continued fractions in characteristic
two~\cite{Hu2023,Hu2024}.

In all known examples of algebraic continued fractions with partial
quotients in $\{a,b\}$, where $a$ and $b$ are algebraically independent
over $\mathbb F_2$, the sequence of partial quotients is $2$-automatic.
Could Mend\`es France's question have a positive answer under the
additional assumption that the letters are algebraically independent?
We prove that this is indeed the case. More generally, for any finite
alphabet $\mathcal A$ of algebraically independent indeterminates over
$\mathbb F_q$, algebraicity over $\mathbb F_q(\mathcal A)$ forces
the sequence of partial quotients to be $p$-automatic
(Theorem~\ref{thm:auto}).

Automaticity is nevertheless insufficient for algebraicity. We
establish two further necessary conditions on the gaps between
successive occurrences of each letter occurring infinitely often
(Theorems~\ref{thm:mean-gap} and~\ref{thm:arithmetic-gap}). The first
requires that the average number of intervening letters remain
bounded. The second requires that the distances between successive
occurrences take only finitely many distinct values after all factors
of $p$ have been removed. In particular, the first criterion shows
that the $p$-automatic word over $\{a,b\}$ in which $a$ occurs precisely
at positions $p^j$, $j\geq 0$, defines a transcendental continued
fraction over $\mathbb F_q(a,b)$ (Corollary~\ref{coro:power-of-p}).

Does this transcendence persist when we replace $a$ and $b$ by
polynomials in a single variable? We prove that it does for every
pair of distinct nonconstant polynomials $A,B\in\mathbb F_p[X]$.
In fact, we may place $A$ at the powers of any integer $m\geq 2$
and $B$ elsewhere. This result follows from a more general transcendence
criterion for continued fractions with polynomial partial quotients
(Theorem~\ref{thm:blocks}).
The case $m=2$ has also been studied in the real setting. The real
continued fraction with partial quotient $2$ at the powers of two
and $1$ elsewhere belongs to a class of continued fractions for which
Adamczewski and Bugeaud~\cite[Theorem~3.1 and p.~889]{AB2010}
obtained a transcendence measure.

Over larger finite fields of characteristic two, the situation is
more delicate. For instance, take $B=X$ and $A=cX$ with
$c\in\mathbb F_4\setminus\mathbb F_2$. Placing $A$ at the powers
of two gives an algebraic continued fraction, whereas placing it at
the powers of three gives a transcendental one. More generally, let
$k$ be a finite field of characteristic $p$ and let $A,B\in k[X]$ be
distinct nonconstant polynomials. We prove that the continued fraction
with $A$ at the powers of $m$ and $B$ elsewhere is algebraic over
$k(X)$ if and only if $p=2$, $A/B\in k$ and $m$ is a power of two
(Corollary~\ref{coro:specialization}).

\goodbreak
\subsection{Main results}

Throughout, we write $\mathbb N=\{0,1,2,\ldots\}$.

Let $q=p^f$, where $p$ is prime and $f\geq 1$ is an integer, and let
$\mathcal{A}=\{a_1,\ldots,a_d\}$ ($d\geq 2$) be a finite set
of algebraically independent indeterminates over $\mathbb F_q$. Write
\[
\mathbb F_q(\mathcal{A})
:=\mathbb F_q(a_1,\ldots,a_d)
\]
and
\[
\mathbb F_q[[\mathcal{A}^{-1}]]
:=\mathbb F_q[[a_1^{-1},\ldots,a_d^{-1}]].
\]
For an infinite word $\mathbf t=t_1t_2\cdots$ over $\mathcal{A}$, set
\begin{equation}\label{eq : gap-cf}
	\alpha=[0;t_1, t_2, t_3, \ldots]
\in\mathbb F_q[[\mathcal{A}^{-1}]].
\end{equation}
The continued fraction is the limit
of its finite convergents in the $(a_1^{-1},\ldots,a_d^{-1})$-adic topology.

\begin{thm}\label{thm:auto}
	If $\alpha$ is algebraic over $\mathbb F_q(\mathcal{A})$, then $\mathbf t$ is 
	$p$-automatic.
\end{thm}
We next consider the gaps between successive occurrences of a letter.
Fix $a\in \mathcal{A}$ occurring infinitely often in $\mathbf t$, and let
\[
1\leq n_0<n_1<n_2<\cdots
\]
be its successive positions. Define
\[
e_k=n_{k+1}-n_k-1\qquad(k\geq 0).
\]
Thus $e_k$ counts the letters between these two occurrences of $a$.
The following two necessary conditions apply separately to every letter
occurring infinitely often.

\begin{thm}[Mean-gap criterion]\label{thm:mean-gap}
If $\alpha$ is algebraic over $\mathbb F_q(\mathcal{A})$, then
\begin{equation}\label{eq : mean-gap-condition}
\sup_{M\geq 1}\frac{1}{M}\sum_{k=0}^{M-1}e_k<\infty.
\end{equation}
\end{thm}

For a positive integer $n$, define its prime-to-$p$ part by
\[
\varphi_p(n)=\frac{n}{p^{v_p(n)}},
\]
where $v_p(n)$ denotes the $p$-adic valuation of $n$.

\begin{thm}[Arithmetic gap criterion]\label{thm:arithmetic-gap}
If $\alpha$ is algebraic over $\mathbb F_q(\mathcal{A})$, then the set
\begin{equation}\label{eq : arithmetic-gap-condition}
\{\varphi_p(e_k+1):k\geq 0\}
\end{equation}
is finite. 
\end{thm}

For $\mathcal{A}=\{a,b\}$, consider the word in which $a$ occurs
precisely at the positions $n_k=p^k$ for $k\geq 0$. Its gaps are
$e_k=(p-1)p^k-1$. Since
\[
\frac{1}{M}\sum_{k=0}^{M-1}\bigl((p-1)p^k-1\bigr)
=\frac{p^M-1-M}{M}\longrightarrow\infty,
\]
Theorem~\ref{thm:mean-gap} gives the following consequence.

\begin{coro}\label{coro:power-of-p}\label{thm:main}
Let $\mathbb F_q$ be a finite field of characteristic $p$, and let $a,b$
be algebraically independent indeterminates over $\mathbb F_q$. For $n\geq 1$, let $t_n=a$ if $n=p^k$
for some $k\geq 0$, and let $t_n=b$ otherwise. Then
\[
\alpha_p=[0;t_1,t_2,\ldots]
\]
is transcendental over $\mathbb F_q(a,b)$.
\end{coro}

The word in Corollary~\ref{coro:power-of-p} is $p$-automatic: the base-$p$
representations of the positions occupied by $a$ are exactly the words
$10^k$ with $k\geq 0$, which are recognized by a finite automaton.
Consequently, the converse of Theorem~\ref{thm:auto} does not hold.

The two gap conditions are independent. Indeed, the word in
Corollary~\ref{coro:power-of-p} satisfies \eqref{eq : arithmetic-gap-condition}
but violates \eqref{eq : mean-gap-condition}. The following example
illustrates the reverse situation.

\begin{eg}
	For $n\geq 1$ define
	\[
	t_n = 
	\begin{cases}
		b, & \mbox{ the canonical base-$p$ expansion of $n$ begins with $10$,} \\
		a, & \mbox{ otherwise.}
	\end{cases}
	\]
	This sequence is $p$-automatic.
  For each $n \geq 0$, the value $p^n$ is 
	in $\{e_k \mid k\in \mathbb N\}$. Therefore the set in 
	\eqref{eq : arithmetic-gap-condition} is infinite and 
	$[0;t_1, t_2, \ldots]$ is transcendental over $\mathbb F_q(a,b)$.
	On the other hand, the mean gap of either letter in $\mathbf t$ is bounded.
\end{eg}

\begin{revision}
We can in fact say more about the powers of $p$. The continued
fraction in Corollary~\ref{coro:power-of-p} remains transcendental
over $\mathbb F_p(X)$ when $a$ and $b$ are replaced by any two
distinct nonconstant polynomials in $\mathbb F_p[X]$. This is a
consequence of the following transcendence criterion for continued
fractions with polynomial partial quotients.

\proposedchanges
\begin{thm}[Proportional gap criterion]\label{thm:blocks}
Let $k$ be a field of characteristic $p>0$, let $B\in k[X]$
be nonconstant, and let the $A_j$ range over a finite set of
nonconstant polynomials in $k[X]$ different from $B$. For integers
$L_j\ge1$ and $D_j\ge0$, put
\[
 \xi=[0;A_0^{L_0}B^{D_0}A_1^{L_1}B^{D_1}\cdots],\qquad
 n_j=\sum_{i\le j}L_i+\sum_{i<j}D_i ,
\]
where exponents denote repetitions.
\begin{enumerate}[label=\textup{(\roman*)}]
\item If $L_j=o(D_j)$ and $D_{j+1}/D_j\to r$ with $1<r<\infty$,
algebraicity of $\xi$ over $k(X)$ forces $r=p^a$ for an integer
$a\ge1$ and $D_j=C r^j+O(1)$ for some $C\in\mathbb Q_{>0}$.
\item Suppose $L_j=o(n_j)$ and, for some $\delta>0$, arbitrarily long
intervals of consecutive indices satisfy $D_j\ge\delta n_j$.
Then $\xi$ is transcendental over $k(X)$ if $p$ is odd, or if
$p=2$ and $A_j/B\notin k$ whenever $L_j=1$.
\end{enumerate}
\end{thm}
In (i), geometric summation gives $n_j\sim D_j/(r-1)$, so the length
conditions in (ii) hold.
\originaltext

For the powers of any integer $m\geq2$, Theorem~\ref{thm:blocks}
and a Frobenius argument in characteristic two give the following
classification.

% Keep the comparison with the earlier criteria on the same page.
\enlargethispage{\baselineskip}
\begin{coro}[Polynomial specializations]\label{coro:specialization}
Let $k$ be a finite field of characteristic $p$, let $A,B\in k[X]$
be distinct nonconstant polynomials, and let $m\geq 2$ be an integer.
Put
\[
 \alpha_m(A,B)=[0;t_1,t_2,\ldots]\in k((X^{-1})),\qquad
 t_n=\begin{cases}
 A,& n=m^j\text{ for some }j\geq 0,\\
 B,& \text{otherwise}.
 \end{cases}
\]
Then $\alpha_m(A,B)$ is algebraic over $k(X)$ if and only if
$p=2$, $A/B\in k$, and $m=2^s$ for some integer $s\geq 1$.
\end{coro}
\nopagebreak[4]
{\ifcomparison\color{red}\fi
The transcendence assertion of Corollary~\ref{coro:specialization}
does not follow from the earlier criteria of Hbaib, Mkaouar and
Tounsi~\cite[Théorème~2]{HMT2006} or Ammous, Driss and
Hbaib~\cite[Theorem~3.2]{ADH2016}.\par}

The proof of Theorem~\ref{thm:blocks} in Section~\ref{sec:blocks} uses two
quadratic approximants and products of continued fraction matrices
at pairs of places. We then prove Corollary~\ref{coro:specialization}
in Section~\ref{sec:specialization}.

\subsection{Methodology}\label{sec:methodology}

Both authors engaged in discussions with ChatGPT (OpenAI) on the
exploration and development of mathematical ideas, arguments, and
proofs, the examination of examples and counterexamples, and the
checking of intermediate calculations.
These discussions took place over approximately a year and involved
several versions of ChatGPT (the latest model being GPT-6.3). We first proved the transcendence of the continued fraction in
Corollary~\ref{coro:power-of-p} for $p=2$. The article took its
present form through successive rounds of simplifying the proof
and generalising the result.

The first author drafted the introduction and Sections~2 and~3.
ChatGPT also assisted with literature searches,
language editing, and \LaTeX{} formatting. The second author is responsible 
for Section~4 and~5.
The authors have verified the mathematical statements, proofs,
and references and take full responsibility for the originality,
accuracy, and integrity of the work and for the final text.
\end{revision}

\section{Proof of Theorem~\ref{thm:auto}}

\begin{lem}\label{lem : alg-compo}
	Let $K$ be an arbitrary field. Suppose $g(x) \in xK[[x]]$ is nonzero and 
	algebraic
	over $K(x)$ and $f(x) \in K[[x]]$ is such that $f(g(x))$ is algebraic over
	$K(x)$. Then $f(x)$ is algebraic over $K(x)$.
\end{lem}

\begin{proof}
	Let $h(x)=f(g(x))$. Since $g$ and $h$ are algebraic over $K(x)$, the field
	extension $K(x,g,h)$ has transcendence degree $1$ over $K$. Therefore
	$g$ and $h$ are algebraically dependent over $K$, which means that there
	exists $P\in K[x,y]$, $P\neq 0$, such that
	\begin{equation}\label{eq:pgh}
	P(g(x),h(x))=0.
	\end{equation}
	Set $Q(x)=P(x,f(x))\in K[[x]]$. Then \eqref{eq:pgh} can be written as
	\begin{equation}\label{eq:qg}
	Q(g(x))=0.
	\end{equation}
	Since $Q$ has coefficients in $K$ and $g\in xK[[x]]$, \eqref{eq:qg}
	implies that $Q(x)=0$. This proves the algebraicity of $f(x)$ over $K(x)$.
\end{proof}

\begin{proof}[Proof of Theorem~\ref{thm:auto}]
	First suppose that the alphabet $\mathcal{A}$ has only two letters $a$ and $b$.

	Suppose $\alpha$ is algebraic. Let $u=b-a$. 
	For $n\geq 1$, define
	\[\xi_n(a,u) = [0;t_n,t_{n+1}, \ldots ] \in a^{-1}\mathbb F_q[[a^{-1},u]],\]
	so that $\alpha(a,b)= \xi_1(a,u)$. Since $\alpha$ is algebraic over
	$\mathbb F_q(a,b)$, $\xi_1$ is algebraic over $\mathbb F_q(a,u)$.

	Since
	\[\xi_n(a,0) = [0 ; a, a, \ldots] =:\beta(a),\]
	we have

	\begin{equation}\label{eq:xi}
	\xi_n(a,u) = \beta(a) + \gamma_n(a) \cdot u + O(u^2) 
	\end{equation}
	for some $\gamma_n(a) \in a^{-1}\mathbb F_q[[a^{-1}]]$. 
	Note that 
	\[ a + \beta(a) = \frac{1}{\beta(a)}.\]

	On the other hand, we can expand the relation between complete quotients.
	Let
	\[\varepsilon_n = (t_n - a)/u \in \{0,1\}.\]
	Then
	\begin{align*}
		\xi_n(a,u) &= \frac{1}{a + \varepsilon_n u + \xi_{n+1}(a,u)}\\
		&=\frac{1}{a + \varepsilon_n u + \beta(a) + \gamma_{n+1}(a) u+ O(u^2)}\\
		&=\frac{1}{1/\beta(a) + \varepsilon_n u + \gamma_{n+1}(a) u+ O(u^2)}\\
		&= \beta(a) - \beta(a)^2(\varepsilon_n + \gamma_{n+1}(a))  \cdot u +
		O(u^2).
	\end{align*}
	Comparing the above expression with \eqref{eq:xi}, we get
	\[\gamma_n(a) = -\beta(a)^2(\varepsilon_n + \gamma_{n+1}(a)).\]
	We apply this identity iteratively to get
	\[
	\gamma_1(a) = \sum_{n=1}^N \varepsilon_n (-\beta(a)^2)^n + (-\beta(a)^2)^N 
	\gamma_{N+1}.
	\]
	Since $\ord_{a^{-1}} \gamma_{N+1}(a) \geq 1$
	and $\ord_{a^{-1}} \beta(a) = 1$, we have
	\begin{equation}\label{eq : gamma}
	  \gamma_1(a) = \sum_{n=1}^\infty \varepsilon_n(-\beta(a)^2)^n.
  \end{equation}
{\ifcomparison\color{red}\fi
	Since $\xi_1(a,u)$ and $\beta(a)$ are algebraic, so is
	$G=(\xi_1(a,u)-\beta(a))/u$, which is regular at $u=0$.
	Clear denominators in a nonzero polynomial relation for $G$
	and divide out the largest power of $u$ common to its coefficients.
	Setting $u=0$ now gives a nonzero polynomial relation for
	$\gamma_1(a)=G(a,0)$. The same argument applies when identifying
	two letters below, using the difference of their inverses in
	place of $u$ and identifying one pair at a time.
	Therefore by Lemma~\ref{lem : alg-compo} and \eqref{eq : gamma},}
	the series
	\[
	\sum_{n=1}^\infty \varepsilon_n x^n 
	\]
	is algebraic over $\mathbb F_q(x)$. 
	We conclude from Christol's theorem that $(\varepsilon_n)_n$, and therefore
	$(t_n)_n$, is $p$-automatic.

	In the general case if $\mathcal{A}$ has more than two letters, we only have to prove
	that each fiber of $\mathbf t$ is $p$-automatic. 
	For each letter $a \in \mathcal{A}$, we map all the other letters in $\mathbf t$
	to a letter $b \neq a$. The resulting $(a,b)$-continued fraction is still 
	algebraic because specialization preserves algebraicity. Therefore the
	$(a,b)$-sequence is $p$-automatic and so is the $a$-fiber of $\mathbf t$. 

\end{proof}

\section{Proof of Theorems~\ref{thm:mean-gap} and \ref{thm:arithmetic-gap}}
	If $\mathcal{A}$ has more than two letters, we specialize all the letters other
	than $a$ to a letter $b\neq a$, and the resulting continued fraction
	is still algebraic. Moreover, removing a prefix of $\mathbf t$ does not
	affect the algebraicity of the continued fraction that it defines.
	Thus we can assume that $\mathcal{A} = \{a,b\}$ and $t_1 = a$. 
\subsection{Jacobi-type continued fraction for $\alpha$}\label{ssec : J-frac}

 Define
  \[
	A =  
	\begin{pmatrix}
		0 & 1 \\
		1 & a\\
	\end{pmatrix}, \quad
	B =  
	\begin{pmatrix}
		0 & 1 \\
		1 & b\\
	\end{pmatrix}, 
	\]
Define
\[  \begin{pmatrix} P_n \\ Q_n \end{pmatrix}
	= AB^{e_0}AB^{e_1}AB^{e_2} \ldots AB^{e_n} \cdot 
	\begin{pmatrix} 0 \\ 1 \end{pmatrix}
	\]
Then
\begin{equation}
	\alpha = \lim_{n} \frac{P_n}{Q_n}.
\end{equation}

Define $q_{-1}=0$, $q_0=1$ and

\begin{equation}\label{eq : q_rec}
q_n = bq_{n-1} + q_{n-2}
\end{equation}
for $n\geq 1$. 
Set $g_{-1}=0$ and
\[
g_k = \frac{ q_{e_k-1}}{q _{e_k}}
\]
for $k\geq 0$.

The main result of this subsection is the following lemma. Note that for its
proof, we only assume that $e_k \in \mathbb N$ for $k\in \mathbb N$ and do not 
use their particular values.
\begin{lem}\label{lem : J-frac}
	The series $\alpha$ can be expressed as the Jacobi-type continued fraction
	\begin{equation} \label{eq : J-frac}
		a \cdot \alpha =
		\cfrac{1}{1+h_0 \cdot  a^{-1} + \cfrac{d_0 \cdot a^{-2}}
		{1+ h_1 \cdot a^{-1} + \cfrac{d_1 \cdot a^{-2}}{1 + h_2 \cdot a^{-1} + 
		\cfrac{d_2 \cdot a^{-2}} {\ddots}
		} }}
	\end{equation}
	where
\[
	h_k = g_{k-1} + g_k \quad \mbox{ and } \quad
d_k = \frac{(-1)^{e_k}}{q^2_{e_k} }
\]
for $k\geq 0$.
\end{lem}

\begin{proof}
	By induction, 
\begin{equation}\label{eq : B}
	B^m =  
	\begin{pmatrix}
		q_{m-2} & q_{m-1}\\
		q_{m-1} & q_{m}
	\end{pmatrix}
\end{equation}
for $m\geq 1$. 
Using the identity 
\[
	q_{m-2}q_m - q_{m-1}^2 = \det B^m = (-1)^m
\]
we obtain
	\begin{equation}\label{eq : B2}
  B^m=	q_m \begin{pmatrix}
		\frac{q_{m-1}^2}{q_m^2}+\frac{(-1)^m}{q_m^2} & \frac{q_{m-1}}{q_m}\\
		\frac{q_{m-1}}{q_m} & 1
	\end{pmatrix}
\end{equation}
for $m\geq 1$.
Also for $m=0$, we verify directly that \eqref{eq : B2} holds.
In particular, 
\[
B^{e_k} = q_{e_k} 
\begin{pmatrix}
	g_k ^2 + d_k & g_k \\
	g_k & 1
\end{pmatrix}
\]
for $k \geq 0$.
Define 
\[
S_k = 
\begin{pmatrix}
	a^{-1} & 0 \\
	-a^{-1} g_{k-1} & 1
\end{pmatrix}
\]
and 
\[
J_k = 
\begin{pmatrix}
	0 & 1 \\
  d_k a^{-2} & 1 + h_k a^{-1}
\end{pmatrix}
\]
for $k \geq 0$.

Then 
\begin{equation}
	AB^{e_k} = a q_{e_k} S_k J_k S_{k+1}^{-1}.
\end{equation}
Consequently,
\begin{equation}
	AB^{e_0}\cdots AB^{e_n} = a^{n+1} \left(\prod_{k=0}^n q_{e_k}\right)
	S_0 J_0 J_1 \cdots J_n S_{n+1}^{-1}.
\end{equation}

Since $S_0 = \begin{pmatrix} a^{-1} & 0 \\ 0 & 1 \end{pmatrix}$ and 
	$S_{n+1}^{-1} \begin{pmatrix} 0 \\ 1 \end{pmatrix} = 
  \begin{pmatrix} 0 \\ 1 \end{pmatrix}$, setting 
		\[
		\begin{pmatrix}
			P_n' \\ Q_n'
		\end{pmatrix}
		=
		J_0J_1 \cdots J_n 
		\begin{pmatrix}
			0 \\ 1 
		\end{pmatrix}, 
		\]
		we have
		\begin{align*}
			a \cdot \alpha = \lim_n \frac{P_n'}{Q_n'}
			=	\cfrac{1}{1+h_0 \cdot  a^{-1} + \cfrac{d_0 \cdot a^{-2}}
		{1+ h_1 \cdot a^{-1} + \cfrac{d_1 \cdot a^{-2}}{1 + h_2 \cdot a^{-1} + 
		\cfrac{d_2 \cdot a^{-2}} {\ddots}
		} }}
		\end{align*}
\end{proof}

\begin{lem}
We write
\[
\alpha = \sum_{m=1}^\infty c_m(b) a^{-m}.
\]
	Then $c_m \in \mathbb F_q(b)$ for $m\geq 1$.
\end{lem}

\begin{proof}
	Jacobi-type continued fractions are generating functions of weighted
	Motzkin paths \cite[Theorem~1]{Flajolet1980}. A Motzkin path of length $n\geq 0$
	goes from $(0,0)$ to $(n,0)$, stays at nonnegative height, and uses the
	steps $(1,1)$, $(1,0)$, and $(1,-1)$. Give each up-step weight $1$, each
	level step at height $k$ weight $-h_k$, and each down-step from height $k+1$
	to $k$ weight $-d_k$. Define the weight $w(P)$ of a path to be the product of 
	its step weights. Then the coefficient of 
	$a^{-n}$ on the right-hand side of equation \eqref{eq : J-frac} is equal to  
	\[ c_{n+1}= \sum _{P } w(P)\]
	where the sum ranges over Motzkin paths of length $n$.
	Therefore $c_{n+1}$, being a finite sum of rational weights, is rational.
\end{proof}

Applying Heilermann's formula over $\mathbb F_q(b)$
\cite[Theorem~2.1(ii)]{Han2016} to \eqref{eq : J-frac},
with
\[a\alpha=\sum_{n\geq 0}c_{n+1}(b)a^{-n},\]
gives the following lemma.
\begin{lem}\label{lem : hankel}
	For every $N \geq 1$, 
\begin{equation}\label{eq : hankel-product}
 H_N:=\det(c_{i+j+1})_{0\leq i,j<N}
=\prod_{k=0}^{N-2}(-d_k)^{N-1-k}
=\frac{\varepsilon_N}
{\displaystyle\prod_{k=0}^{N-2}q_{e_k}^{\,2(N-1-k)}},
\end{equation}
where
\[
\varepsilon_N=(-1)^{\sum_{k=0}^{N-2}(e_k+1)(N-1-k)}
\in\mathbb F_q^{\times}.
\]
\end{lem}

\subsection{Coefficients of algebraic series}\label{ssec : cartier}

Let $\mathbb F_q$ be a finite field of characteristic $p$.

For a univariate formal power series $f = \sum_{n \in \mathbb N} f_n b^{-n}$, we define
\[\Lambda_{e, j} f = \sum_{n \in \mathbb N} f_{q^e n +j } b^{-n}
\]
for $e \in \mathbb N$ and $0 \leq j < q^e$. 
The $q$-kernel of $f$ is defined to be
\[ \mathcal{K} (f) = 
\{
  \Lambda_{e,j}\; f  \mid e \in \mathbb N,\; 0 \leq j < q^e
\}.
\]
Since $c^{q^e}=c$ for all $c\in\mathbb F_q$, every
$f\in\mathbb F_q[[b^{-1}]]$ satisfies
\[ f =  \sum_{j=0}^{q^e-1} b^{-j} (\Lambda_{e,j} f)^{q^e}. \]

For a bivariate formal power series  
\[ g = \sum_{m,n \in \mathbb N} g_{m,n} a^{-m} b^{-n}\] 
we define 
\[\Lambda_{e,j,k}\; g = \sum_{m,n \in \mathbb N} g_{q^e m+j,q^e n+k} a^{-m} b^{-n},\] 
for $e \in \mathbb N$ and $0 \leq j,k < q^e$.
The $q$-kernel of $g$ is defined to be
\[ \mathcal{K} (g) = 
\{
  \Lambda_{e,j,k}\; g  \mid e \in \mathbb N,\; 0 \leq j, k < q^e
\}.
\]

\begin{thm}[Christol--Salon {\cite{CKMR1980}, \cite{Salon1987}}]\label{thm : christol-salon}
	For a formal power series $g = \sum_{m,n \in \mathbb N} g_{m,n} a^{-m}b^{-n}$ in 
	$\mathbb F_q [[a^{-1},b^{-1}]]$, the following assertions are equivalent.
	\begin{enumerate}[ label=\textup{(\roman*)}] 
		\item $g$ is algebraic over $\mathbb F_q (a, b)$.
    \item
			The sequence $(g_{m,n})$ is $q$-automatic (equivalently, $p$-automatic).
		\item 
			The $q$-kernel of $g$ is finite.
	\end{enumerate}
\end{thm}

\begin{lem}\label{lem : alg}
	Suppose 
	\[g = \sum_{m \in \mathbb N} g_m (b) a^{-m} \in 
	\mathbb F_q (b) [[a^{-1}]]  \cap \mathbb F_q [[a^{-1},b^{-1}]] \]
	is algebraic over $\mathbb F_q (a,b)$. Then there exists 
  a nonzero	$D \in \mathbb F_q[b] $ such that
	\[
	D^m g_m \in \mathbb F_q[b]
	\]
	for all $m \geq 1$. 
\end{lem}

{\ifcomparison\color{red}\fi
This lemma follows from Bell, Bruin and Coons~\cite[Lemma~2.1]{BBC}
by taking $R=\mathbb F_q[b]$, $z=a^{-1}$ and $F(z)=g-g_0(b)$.
We give a direct proof using the $q$-kernel.\par}

\begin{proof}
	By Theorem~\ref{thm : christol-salon},  since $g$ is algebraic, its $q$-kernel
	$\mathcal{K} (g)$ is finite. In particular, the set
\[
\mathcal{K}_0 (g) := \{ f(\infty,b) \mid f \in \mathcal{K} (g) \}
\]
is finite, where $f(\infty,b)$ is defined to be
\[\sum_{n\in \mathbb N}  f_{0,n} b^{-n}.\]
	For $e\in \mathbb N$ such that $m < q^e$, and for $0\leq j < q^e$,  
\begin{equation}\label{eq : ker}
	\Lambda_{e,j} g_m(b)\left( =
\sum_{n\in \mathbb N} g_{m, q^e n + j} b^{-n}
	\right)=
(\Lambda_{e,m,j} g )(\infty, b) \in \mathcal{K}_0(g).
\end{equation}

Since $g_m$ is assumed to be rational, every element in its $q$-kernel is also
	rational (a formal power series over $\mathbb F_q$ is rational if and only if
	its coefficient sequence is ultimately periodic). Equation \eqref{eq : ker}
	shows that every element of $\mathcal K_0(g)$ is in the $q$-kernel of some
	$g_m$, and therefore rational.
	Let $D_0$ be a common denominator for elements in $\mathcal{K}_0(g)$ and set
	$D = D_0^q b^q$.
For $m\geq 1$, let $e = \lfloor \log_q m \rfloor + 1$ so that $m < q^e \leq mq$. 
We have
\[
	D^m g_m =
  D^m \sum_{j=0}^{q^e-1} b^{-j} (\Lambda_{e,j} g_m)^{q^e}
  =	\sum_{j=0}^{q^e-1} b^{mq-j} \cdot D_0^{mq} (\Lambda_{e,j} g_m)^{q^e}
	\in \mathbb F_q[b].
\]
\end{proof}

From this we deduce the following
result which will be used in the proofs of Theorems~\ref{thm:mean-gap} and
\ref{thm:arithmetic-gap}.
\begin{lem}\label{lem : alg-hankel}
	Suppose $\alpha$ is algebraic over $\mathbb F_q(a,b)$. Let $D$ be as in Lemma~\ref{lem : alg} when we take $g$  to be $\alpha$. Then for all $N\geq 1$,
	\[D^{N^2} H_N \in \mathbb F_q[b].\]
\end{lem}
\begin{proof}
	By Lemma~\ref{lem : alg}, for all $0\leq i,j<N$, 
	\[D^{i+j+1} c_{i+j+1} \in \mathbb F_q[b].\]
	Therefore
	\[\det \left(D^{i+j+1} c_{i+j+1}\right)_{0\leq i,j<N} \in \mathbb F_q[b].\]
	On the other hand, 
	\[\det \left(D^{j}\left(D^{i+1} c_{i+j+1}\right)\right)_{0\leq i,j<N} 
	=D^{\sum_{j=0}^{N-1} j} \cdot D^{\sum _{i=0}^{N-1} (i+1)} \cdot H_N
	=D^{N^2} H_N,
	\]
	which finishes the proof.
\end{proof}

\subsection{Proof of the mean-gap criterion}

\begin{proof}[Proof of Theorem~\ref{thm:mean-gap}]
	Since each $q_{e_k}$ is monic of degree $e_k$, by Lemma~\ref{lem : hankel},
  the	denominator of $H_N$ has degree
	\[ 2\sum_{k=0}^{N-2}(N-1-k)e_k.  \]
	Since $\alpha$ is assumed to be algebraic, by Lemma~\ref{lem : alg-hankel}, 
	\[ 2\sum_{k=0}^{N-2}(N-1-k)e_k \leq N^2 \cdot \deg D.  \]
	For $M\geq 1$, let $N = 2M$. We have 
	$M\leq N-1-k$ for $k\leq M-1$
	and therefore
	\[2\sum_{k=0}^{M-1}M e_k \leq  2\sum_{k=0}^{M-1}(N-1-k)e_k \leq 4M^2 \cdot \deg D.  \]
	Dividing both sides by $2M^2$ gives the desired result
	\[ \frac{1}{M}\sum_{k=0}^{M-1} e_k \leq 2  \deg D.\]
\end{proof}

\subsection{Proof of the arithmetic-gap criterion}

\begin{proof}[Proof of Theorem~\ref{thm:arithmetic-gap}]
	Suppose that $\alpha$ is algebraic. By Lemmas~\ref{lem : hankel} and
	\ref{lem : alg-hankel}, for every $k\in \mathbb N$, every root of $q_{e_k}$ 
	lies in the finite set of roots of $D$.
	
	Let $\beta$ be an element of $\overline{\mathbb F}_q$ such that the polynomial 
	\[X^2 - \beta X -1\]
	has two distinct roots $r_1$ and $r_2$ in  $\overline{\mathbb F}_q$.  
	The sequences $(r_1^n)_n$ and $(r_2^n)_n$ then form a basis for the 
	vector space of sequences $(s_n)_n$ satisfying 
	\[s_{n} = \beta s_{n-1} + s_{n-2}.\]
	From the initial values $s_0=q_0=1$ and $s_1=q_1(\beta) = \beta$, we obtain
	\[q_n(\beta) = s_n = \frac{r_1^{n+1}-r_2^{n+1}}{r_1 - r_2}.\]
	Therefore $\beta$ is a root of $q_{e_k}$ whenever 
	\[ \left(\frac{r_1}{r_2}\right)^{\varphi_p (e_k+1)} = 1. \]

	For $\gamma \in \overline{\mathbb F}_q$, $\gamma \neq 1$ such that
	\begin{equation}\label{eq : root}
	\gamma ^{\varphi_p (e_k+1)} =1, 
	\end{equation}
	we choose
	$r_2$ such that $r_2^2 = -1/\gamma$ and set $r_1 = \gamma \cdot r_2$
	and $\beta = r_1 + r_2$. The above argument gives $q_{e_k}(\beta)=0$. 
	This correspondence sends
	at most two such $\gamma$'s to the same $\beta$. 
	Since there are finitely many $\beta$ for which there exists $k\in \mathbb N$
	for which $q_{e_k}(\beta)=0$, there are only finitely many elements
	$\gamma \in \overline{\mathbb F}_q$ for which there exists $k\in \mathbb N$ 
	satisfying \eqref{eq : root}.
	This proves that 
	\[\{\varphi_p(e_k+1) \mid k\geq 0\}\]
	is a finite set.
\end{proof}

\begin{revision}
\proposedchanges
\section{Proof of the proportional gap criterion}\label{sec:blocks}

\originaltext

Let $k$ and $B$ be as in Theorem~\ref{thm:blocks}. In this section
and the next, we write $v$ for the order on $k((X^{-1}))$ normalized
by $v(X)=-1$. For $C\in k[X]$, write $T_C(x)=C+1/x$. Put
\[
 h=[B;B,B,\ldots],\qquad h'=-1/h,\qquad
 \tau=h'/h,\qquad w(x)=\frac{h-x}{x-h'}.
\]
Then $h,h'$ are the roots of $Y^2-BY-1$, and
$w(T_B(x))=\tau w(x)$.

\subsection{Two approximations}
We begin with a bound for individual runs.

\begin{prop}\label{prop:run-bound}
In the notation of Theorem~\ref{thm:blocks}, without the additional
hypotheses of \textup{(i)} or \textup{(ii)}, algebraicity of $\xi$
over $k(X)$ implies $D_j=O(n_j)$. In particular, if
\mbox{$\limsup_{j\to\infty} D_j/n_j=\infty$}, then $\xi$ is transcendental
over $k(X)$.
\end{prop}

\begin{proof}
Suppose $\theta=1/\xi$ is algebraic and put $b=\deg B$. Passing to
$\kappa=\overline k$ preserves proportionality. The roots $h,h'$ are
conjugate over $\kappa(X)$ since a rational root of $Y^2-BY-1$ would
be a polynomial dividing $1$. Also $\theta$ is separable. Indeed,
if its minimal equation involved only $\theta^p$, clearing
denominators and grouping powers of $X$ modulo $p$ would give
$\sum_{i=0}^{p-1} X^i P_i(X,\theta)^p=0$. The Laurent exponents in
different summands are disjoint, giving a nontrivial equation of
smaller degree.

Take a finite Galois extension $F/\kappa(X)$ containing $h,\theta$,
and extend the given Laurent series valuation to $F$.
Write $v(F^\times)=e^{-1}\mathbb Z$. Represent $T_C$ by
$\left(\begin{smallmatrix}C&1\\1&0\end{smallmatrix}\right)$.
Let $M_j$ be the prefix product through position $n_j$ and
$H=H_j\asymp n_j$ the sum of the degrees in this prefix. Put
$(U_z,V_z)^t=M_j(z,1)^t$, $\beta_j=M_j(h)$ and $\beta'_j=M_j(h')$.
For $z=h,h'$ and large $j$ we have
\begin{equation}\label{eq:block-orders}
 v(V_z)=-H+O(1),\qquad
 v(U_z-\theta V_z)=
 \begin{cases}
 H+2bD_j+O(1),&z=h,\\
 H+O(1),&z=h'.
 \end{cases}
\end{equation}
Indeed, the bottom row $(R,R')$ of $M_j$ has $\deg R=H-\deg A_0$.
By reversal $R/R'$ has polynomial part $A_j\ne B$, so
$v(R'/R-1/h)=O(1)$. Write $x=M_j^{-1}(\theta)=T_B^{D_j}(u)$.
Since $u$ has polynomial part $A_{j+1}\ne B$, we have $v(w(u))=O(1)$.
Thus $v(x-h')=O(1)$ and $v(w(x))=D_jv(\tau)+v(w(u))=2bD_j+O(1)$.
Now use $U_z-\theta V_z=\det(M_j)(z-x)/V_x$ and $v(V_x)=-H+O(1)$.

\proposedchanges
Choose a fixed nonzero $P\in\kappa[X]$ making $P\theta$ integral over
$\kappa[X]$. Since $h$ is integral, $Z_j=P(U_h-\theta V_h)$ is integral
and nonzero by~\eqref{eq:block-orders}. Its norm is a nonzero polynomial.
The entries of $M_j$ have degree at most $H_j$, so all conjugates of
$Z_j$ have order at least $-H_j-O(1)$. For $Z_j$ itself we use
\eqref{eq:block-orders}. With $d=[F:\kappa(X)]$ this gives
\[
 0\ge v\bigl(N_{F/\kappa(X)}(Z_j)\bigr)
 \ge 2bD_j-(d-2)H_j-O(1),
\]
which proves the assertion since $H_j\asymp n_j$.
\originaltext
\end{proof}

Retain the notation and the assumption of algebraicity. Call $j$ \emph{good} if $D_j\ge\delta n_j$.
In both parts of Theorem~\ref{thm:blocks}, $L_j=o(n_j)$ and for some
$\delta>0$ there are arbitrarily long intervals of good indices.
At large good indices, $D_j\asymp H_j$ by Proposition~\ref{prop:run-bound}.

\subsection{A dimension count}
For a power $Q$ of $p$ and a finite-dimensional $\kappa$-space
$W\subset F$, let $WF^Q$ denote its span over $F^Q$.
We say a family has a \emph{bounded representation at $Q$} if its
members are quotients of elements of $WF^Q$ with $W$ fixed as $Q$
and the other indices vary. A fixed number of field operations
preserves this property, by clearing denominators.

For large $Q$ any $\kappa$-basis of $W$ remains independent over
$F^Q$, and every nonzero such quotient $u$ satisfies
\begin{equation}\label{eq:block-lattice}
                   ev(u)\in Q\mathbb Z+O_W(1).
\end{equation}
Indeed, choose a basis of distinct orders by eliminating leading
coefficients (the residue field is $\kappa$). In a linear combination
over $F^Q$ the nonzero terms then have distinct orders modulo $Q$
after multiplication by $e$. The least order gives the assertion.
This argument works at any place of any finite extension of $F$,
with the corresponding normalization.

\proposedchanges
\begin{lem}\label{lem:block-bounded}
Fix $\eta>0$ sufficiently small. Let $Q_j$ be the largest power of $p$
not exceeding $\eta H_j$ for $j$ sufficiently large. At good indices
$j$, both $\beta_j$ and $\beta'_j$ have bounded representations at $Q_j$.
\end{lem}
\originaltext
\begin{proof}
Put $Q=Q_j$. At each place $P$ of $F$ over infinity write
$\ord_P=e_P v\circ\sigma$ with $\sigma\in\operatorname{Gal}(F/\kappa(X))$,
where $e_P=-\ord_P X$, and put $\gamma_P=\sigma^{-1}\theta$. Take $\sigma=1$ at the place
$P_0$ of $v$, where $e_{P_0}=e$. Since $\sigma h$ is $h$ or $h'$,
\eqref{eq:block-orders} gives
\[
 \ord_P(U_h-\gamma_PV_h)\ge e_PH_P-O(1),\qquad
 \ord_P V_h\ge-e_PH-O(1),
\]
where $H_P=H$ except that $H_{P_0}=H+2bD_j$.

Let $W_t$ be the $\kappa$-span of the monomials of total degree
at most $t$ in the finitely many $\gamma_P$. Write $m=\dim W_t$,
$\ell=\dim W_{t+1}$. We can choose $t$ with $\ell/m$ arbitrarily
close to $1$, since these dimensions grow at most polynomially.
Extend a basis $a_1,\ldots,a_m$ of $W_t$ to a basis of $W_{t+1}$.
Then $\gamma_P a_i=\sum_{s=1}^{\ell} c_{Psi}a_s$ for $i\le m$,
with $c_{Psi}\in\kappa$.

Set $R_P=\lfloor e_PH_P/Q\rfloor-1$, $S_P=\lceil e_PH/Q\rceil+1$.
Seek $m+\ell$ functions $u_i,w_s$ regular away from infinity, of
pole order at most $R_P$ at each $P\mid\infty$, such that
\begin{equation}\label{eq:block-match}
 \ord_P\left(w_s+\sum_{i=1}^m c_{Psi}^{1/Q}u_i\right)\ge S_P
 \quad(P\mid\infty,\ 1\le s\le\ell).
\end{equation}
Each unknown contributes at least $\sum_P R_P-O_F(1)$ parameters.
Indeed, multiply a $\kappa(X)$-basis of $F$, integral away from
infinity, by arbitrary polynomials of degree at most $T-C$.
This gives $[F:\kappa(X)](T-C+1)$ parameters and, for fixed
$C$ large enough, pole orders at most $e_PT$.
Taking $T$ large, imposing the bounds $R_P$ costs at most
$\sum_P(e_PT-R_P)$ coefficients, and
$\sum_{P\mid\infty}e_P=[F:\kappa(X)]$ since all residue degrees
are one. Each pair $(P,s)$ in \eqref{eq:block-match} costs
at most $R_P+S_P$ further linear conditions. Thus the remaining
dimension is at least
\[
 m\sum_P R_P-\ell\sum_P S_P-O_t(1)
 =\frac{2me bD_j-(\ell-m)[F:\kappa(X)]H}{Q}-O_t(1)>0
\]
\proposedchanges
for $\ell/m$ sufficiently close to $1$ and then $\eta$ small, since $bD_j/H$ is bounded below by a positive constant.
\originaltext

For a nonzero solution put $U=\sum_i a_i u_i^Q$, $V=\sum_s a_s w_s^Q$.
At $P\mid\infty$ write
\[
 U_h U+V_h V=(U_h-\gamma_PV_h)U
       +V_h\sum_s a_s\left(w_s+\sum_i c_{Psi}^{1/Q}u_i\right)^Q.
\]
Both terms have order at least $Q-O_t(1)$ by the definitions of
$R_P,S_P$ and \eqref{eq:block-match}. The finite poles of the left
side are bounded independently of $j$, since the $a_s$ are fixed and $h$
is integral over $\kappa[X]$.
Equality of the degrees of the zero and pole divisors therefore
forces this function to vanish for large $j$. Independence over $F^Q$ excludes
$U=V=0$, so $\beta_j=-V/U$. Conjugation gives the assertion for
$\beta'_j$ as well.
\end{proof}

\subsection{The lengths of the blocks}
By \eqref{eq:block-orders},
$v((\theta-\beta_j)/(\theta-\beta'_j))=2bD_j+O(1)$.
Apply Lemma~\ref{lem:block-bounded} and \eqref{eq:block-lattice}
to this ratio. With $M=2be$ we get
\begin{equation}\label{eq:block-digits}
 MD_j=s_j Q_j+f_j,\qquad
 s_j,f_j\in\mathbb Z,\qquad 1\le s_j=O(1),\qquad f_j=O(1),
\end{equation}
\proposedchanges
since $Q_j$ and $D_j$ are comparable. As
$n_{j+1}=n_j+D_j+L_{j+1}$ and $L_{j+1}=o(n_{j+1})$, we have
$n_{j+1}\asymp n_j$ and $L_{j+1}=o(Q_j)$. Hence $1+\epsilon\le H_{j+1}/H_j\le C$
for fixed $\epsilon>0$ and $C$, since $H_{j+1}-H_j=bD_j+L_{j+1}\deg A_{j+1}$.
Thus $Q_{j+1}/Q_j$ is a bounded power of $p$ for consecutive good indices.

In case (i) every sufficiently large index is good. The ratios
\originaltext
$s_{j+1}Q_{j+1}/(s_jQ_j)$ tend to $r$ and take only finitely many
values, hence eventually equal $r$. Thus $r$ is rational and,
for any sufficiently large fixed $j$,
\[
 s_j r^i=s_{j+i}Q_{j+i}/Q_j\qquad(i\ge0).
\]
The right side is an integer with bounded prime-to-$p$ part, since
$Q_j\mid Q_{j+i}$. Hence $r$ is an integer and has no prime divisor
other than $p$. Fix a sufficiently large $J$. Then
$s_jQ_j=s_JQ_Jr^{j-J}$ for $j\ge J$, so \eqref{eq:block-digits}
gives $D_j=Cr^j+O(1)$ with $C=s_JQ_J/(Mr^J)$.
This proves the first assertion, with no restriction on
proportional letters.

\proposedchanges
We now prove (ii). Assume $A_j/B\notin k$ whenever $p=2$
and $L_j=1$. Restrict attention to intervals of consecutive good indices. Put
\originaltext
\[
 S=\begin{pmatrix}h'&h\\1&1\end{pmatrix},\qquad
 N_j=S^{-1}T_{A_j}^{L_j}S,\qquad
 \Delta(P)=\frac{P_{12}P_{21}}{\det P}.
\]
As $S^{-1}T_BS=\operatorname{diag}(h',h)$, we have, up to scalar,
\begin{equation}\label{eq:block-product}
 P_{j,n}=S^{-1}M_j^{-1}M_{j+n}S
 \ \sim\ \prod_{i=0}^{n-1}
 \operatorname{diag}(\tau^{D_{j+i}},1)N_{j+i+1}.
\end{equation}
Taking determinants of pairs of columns of $M_j S$ and $M_{j+n}S$
gives
\[
 \Delta(P_{j,n})=
 -\frac{(\beta'_j-\beta'_{j+n})(\beta_j-\beta_{j+n})}
 {(\beta'_j-\beta_j)(\beta'_{j+n}-\beta_{j+n})}.
\]
\proposedchanges
Thus $\Delta(P_{j,n})$ has a bounded representation at $Q_j$ whenever
$j,j+n$ lie in the same interval, since $F^{Q_{j+n}}\subseteq F^{Q_j}$.

For consecutive good indices $j,j+1$, take $n=1$, $A=A_{j+1}$, $L=L_{j+1}$ and use the continuants
\originaltext
$q_i(A)$ of \eqref{eq : q_rec} with $b$ replaced by $A$.
Since $T_A^L=q_{L-1}(A)T_A+q_{L-2}(A)I$ and $hh'=-1$,
\begin{equation}\label{eq:block-delta}
 \Delta(P_{j,1})=\Delta(N_{j+1})
   =(-1)^L\left(\frac{(A-B)q_{L-1}(A)}{h-h'}\right)^2 .
\end{equation}
Its order is $-2L\deg A+O(1)=o(Q_j)$, so \eqref{eq:block-lattice}
\proposedchanges
forces it to be bounded. Hence $L_{j+1}$ is uniformly bounded,
so only finitely many $N_{j+1}$ occur on these pairs.
\originaltext

Each $\Delta(N_j)$ is nonconstant. For odd $p$, $h-h'=2h-B$
is irrational over $\kappa(X)$. For $p=2$ we have $h-h'=B$,
so the claim for $L=1$ is our hypothesis. For $L\ge2$,
$(A-B)q_{L-1}(A)$ has degree greater than $\deg B$ unless
$L=2$ and $A-B$ is constant, when $(A-B)A$ is still not
proportional to $B$. In particular every entry of $N_j$ is nonzero,
since $N_{11}N_{22}/\det N=1+\Delta(N)$.

\proposedchanges
\subsection{Products on long intervals}
Take intervals of good indices of lengths tending to infinity with left
endpoints $j\to\infty$. Write $Q=Q_j$. For each fixed $i\ge1$, the data
\[
    A_{j+i},\quad L_{j+i},\quad f_{j+i},\quad
    r_i=s_{j+i}Q_{j+i}/Q
\]
have finitely many possibilities. Pass to a diagonal subsequence on which
each tuple is eventually fixed, and write $C_i,\ell_i,c_i,r_i$ for its
values. For fixed $i$ we eventually have $MD_{j+i}=r_iQ+c_i$.
Since $Q_{j+i}/Q$ is a power of $p$ dividing $r_i$ and is at least
$(1+\epsilon)^i/p$, we have $v_p(r_i)\to\infty$ as $i\to\infty$.

For fixed $i$ and large $j$, the prefix matrix $R_i$ just before $A_{j+i}^{L_{j+i}}$ maps
\[
 (h,h',T_{C_i}^{\ell_i}(h))\longmapsto
 (\beta_{j+i-1},\beta'_{j+i-1},\beta_{j+i}).
\]
The three inputs are distinct since the last has polynomial part $C_i$.
They range over a finite set, and the outputs have bounded representations
at $Q$ by Lemma~\ref{lem:block-bounded}, since $Q$ divides $Q_{j+i-1}$
and $Q_{j+i}$. Solving for a fractional linear map
from three images gives a representative of $R_i$ whose entries have
bounded representations at $Q$, uniformly in $i$.

Choose $\rho^{2M}=\tau$, set $E=F(\rho)$, and put
\[
 G_i=S^{-1}T_{C_i}^{\ell_i}S\operatorname{diag}(\rho^{c_i},\rho^{-c_i}),
 \qquad F_{u,v}(Z)=\prod_{i=u}^{v-1}G_i\operatorname{diag}(Z^{r_i},1).
\]
For fixed $1\le u<v$ and sufficiently large $j$ in our subsequence,
$F_{u,v}(\rho^{2Q})\sim S^{-1}R_u^{-1}R_vS$, since
$\tau^{D_{j+i}}=\rho^{2c_i}(\rho^{2Q})^{r_i}$.
For any entry $f$ of $F_{u,v}$, the ratio $f^2/\det F_{u,v}$ is
invariant under scaling. The determinant evaluates into $E^Q$ since
$\det G_i=\pm1$. Thus $g(\rho^{2Q})$, where $g=f^2$, is a quotient of
elements of $WE^Q$ with $W$ fixed independently of $u,v$.
We claim that $g(Z)$ is a quotient of polynomials with coefficients in $W$.
Indeed, for a basis $w_1,\ldots,w_d$ of $W$, consider the list
\[
             w_1,\ldots,w_d,\quad g(Z)w_1,\ldots,g(Z)w_d .
\]
Expand it in a $\kappa$-basis of the space spanned by $W$ and
its products with the coefficients of $g$. This basis stays
independent over $E^{Q}$ for large $j$ by the argument for
\eqref{eq:block-lattice}. At $Z=\rho^{2Q}\in E^{Q}$ the list
is dependent over $E^{Q}$. Thus the coordinate matrix over
$\kappa[Z,Z^{-1}]$ has rank less than $2d$ already over $\kappa(Z)$,
since the evaluation point is transcendental over $\kappa$.
Clearing denominators in a dependence proves the claim.

At each place of $E$ the orders of nonzero elements of $W$ are bounded
above and below. The minimum order of the coefficients of a polynomial
is additive on products, by reduction at the place after scaling.
Thus the coefficients of $g$, and hence of $f$, have uniformly bounded
poles. Poles can occur only at poles of the finitely many distinct $G_i$. Consequently all
coefficients lie in a fixed finite-dimensional $\kappa$-space, since
principal parts determine a function up to a constant.

\subsection{Complementary paths}
We apply the following lemma to the products just constructed.
Indeed, $\gcd_{l\ge i} r_l\to\infty$ since $v_p(r_i)\to\infty$.
Right multiplication by a diagonal matrix preserves $\Delta$, so
$\chi(G_i)=1+1/\Delta(G_i)$ is nonconstant by \eqref{eq:block-delta}.
The lemma contradicts the preceding coefficient bound and completes
the proof of Theorem~\ref{thm:blocks}.

\begin{lem}
Let \(E\) be a function field of one variable over an algebraically closed field \(\kappa\).
Let the \(G_i\), \(i\ge1\), range over a finite set of invertible \(2\times2\) matrices over \(E\)
with all entries nonzero. Assume that for each such matrix
\(\chi(G)=G_{11}G_{22}/(G_{12}G_{21})\notin\kappa\).
For positive integers \(r_i\) and an indeterminate \(Z\), set
\[
  g_i=\gcd_{l\ge i} r_l,\qquad \mathcal D_i=\operatorname{diag}(Z^{r_i},1),\qquad
  F_{i,j}=\prod_{l=i}^{j-1}G_l \mathcal D_l\quad(j\ge i),\quad F_{i,i}=I .
\]
If \(g_i\to\infty\), the coefficients of the entries of all \(F_{i,j}\)
cannot lie in one finite-dimensional \(\kappa\)-subspace of \(E\).

\end{lem}
\begin{proof}
Suppose they lie in such a space \(V\). Choose a finite set of more than \(\dim_\kappa V\) places
of \(E\) where \(V\) is regular, the matrices specialize to invertible matrices
with all entries nonzero, and each \(\chi(G)\) takes pairwise distinct values.
This is possible since every nonconstant function takes any prescribed value
at only finitely many places. Denote evaluation at a chosen place \(x\) by \(G(x)\).

\par\smallskip\noindent\textit{Relations at two places.}
For a subset \(S\) of these places let \(R_i(S)\) consist of all families
\(u=(u_x)_{x\in S}\) of two-component columns over \(\kappa(Z)\) such that
\[
              \sum_{x\in S}u_x^{\mathsf T} F_{i,j}(x)=0\qquad(j\ge i).
\]
Here evaluation fixes \(Z\). For the full set, the columns obtained by stacking
the \(F_{i,j}(x)\) span a space of dimension at most \(2\dim V\), by expanding
in a basis of \(V\). Hence relations exist. Choose \(S\) of least size
admitting a nonzero relation at \emph{any} index. It has at least two points
since \(F_{i,i}=I\). Projection to any single point is injective on \(R_i(S)\) by minimality.
The map \(u_x\mapsto \mathcal D_i G_i(x)^{\mathsf T} u_x\) at each \(x\) injects \(R_i(S)\)
into \(R_{i+1}(S)\) since \(F_{i,j}=G_i\mathcal D_iF_{i+1,j}\) for \(j>i\).
Thus on a tail it is an isomorphism of dimension one or two.

Fix distinct \(x,y\in S\). In dimension one put \(B_i=u_xu_y^{\mathsf T}\) for a basis \(u\).
In dimension two put \(B_i=u_xv_y^{\mathsf T}-v_xu_y^{\mathsf T}\) for a basis \(u,v\).
The projections being injective, \(B_i\ne0\). A basis change only multiplies
\(B_i\) by a scalar (its determinant in dimension two).
The equations for \(R_i(S)\) are over \(\kappa(Z^{g_i})\), so a basis can be chosen
over that field. Thus every ratio of nonzero entries of \(B_i\) lies in
\(\kappa(Z^{g_i})\). Clear denominators once at the start of the tail, then
propagate Laurent polynomial representatives by
\[
             B_{i+1}= Z^{-r_i}\mathcal D_i\,G_i(x)^{\mathsf T} B_i G_i(y)\,\mathcal D_i .
\]
\par\smallskip\noindent\textit{Extreme exponents.}
The two diagonal entries shift by \(+r_i,-r_i\), and the off-diagonal entries
do not shift. If the highest exponent increases, its coefficient matrix is
supported only at \(11\). At the next step multiplication by the two constant
matrices makes all four leading entries nonzero. The highest exponent therefore
increases again. At every subsequent step \(l\), the degrees of entries \(11\)
and \(12\) of \(B_{l+1}\) differ by \(r_l\). Their ratio forces
\(g_{l+1}\mid r_l\), hence \(g_l=g_{l+1}\) forever, a contradiction.
The lowest exponent cannot decrease by the same argument with \(22\).
All exponents therefore stay in a fixed interval.

\par\smallskip\noindent\textit{Complementary states.}
Every entry ratio now has bounded rational degree, hence is constant for
large \(i\), since a nonconstant element of \(\kappa(Z^{g_i})\) has degree at least
\(g_i\). Up to scalar, \(B_i\) is then constant. Only positions \(12,21\)
share a shift. A single nonzero entry would produce four nonzero entries
with three distinct shifts at the next step. Thus eventually \(B_i\) is anti-diagonal
with both entries nonzero. Writing \(B_i\sim\left(\begin{smallmatrix}0&a\\ b&0\end{smallmatrix}\right)\) and \(G=G_i\), the
vanishing diagonal of \(G(x)^{\mathsf T} B_i G(y)\) gives
\[
  \frac{G_{1t}(x)G_{2t}(y)}{G_{2t}(x)G_{1t}(y)}=-\frac{b}{a}
  \qquad(t=1,2).
\]
Thus \(\chi(G_i(x))=\chi(G_i(y))\), contrary to our choice. \end{proof}
\originaltext
\end{revision}

\begin{revision}
\section{Polynomial specializations}\label{sec:specialization}

The sufficient condition in Corollary~\ref{coro:specialization} follows
from a theorem of Lasjaunias~\cite[Theorem~2.4]{Lasjaunias2017}
(see also Lasjaunias and Yao~\cite[Proposition~1]{LasjauniasYao2017}).
We give a direct proof using Frobenius.

We retain the notation $v,T_C,h,h',\tau,w$ introduced at the
beginning of Section~\ref{sec:blocks}.

\begin{proof}[Proof of Corollary~\ref{coro:specialization}]
In the notation of Theorem~\ref{thm:blocks}, the word defining
$\alpha_m(A,B)$ has $A_j=A$, $L_j=1$, $n_j=m^j$ and
$D_j=(m-1)m^j-1$. Thus
\[
 \frac{D_j}{n_j}\longrightarrow m-1>0,\qquad
 \frac{D_{j+1}}{D_j}\longrightarrow m.
\]
If $\alpha_m(A,B)$ is algebraic, part~\textup{(ii)} of
Theorem~\ref{thm:blocks} forces $p=2$ and $A/B\in k$.
Part~\textup{(i)} then forces $m$ to be a power of two.

Conversely, let $p=2$, $A=cB$ with $c\in k\setminus\{0,1\}$, and
$m=2^s$. Write $x_j$ for the complete quotient beginning at $m^j$.
With $d_j=(m-1)m^j$ we have
$x_j=T_B^{d_j}(x_{j+1})+A-B$. Since $h-h'=B$, applying $w$ gives
\[
 y_j=G_j(y_{j+1}),\qquad y_j=w(x_j),\qquad
 G_j(u)=\frac{c\tau^{d_j}u+c+1}{(c+1)\tau^{d_j}u+c}.
\]
Each $y_j$ is a unit since $x_j$ has polynomial part $cB$,
whereas $h$ has polynomial part $B$.
The determinant of $G_j$ is $\tau^{d_j}$. Thus for units $u,u'$ the
two denominators are units and
\[
 v(G_j(u)-G_j(u'))=v(u-u')+d_j v(\tau),
 \qquad v(\tau)=2\deg B>0.
\]
Thus the recursion determines its sequence of units uniquely, since
the sum of the gains from any given index diverges.

Write $|k|=2^f$ and $Q=m^f$. Then $c^Q=c$ and $Qd_j=d_{j+f}$.
Hence $(y_j^Q)_{j\ge0}$ and $(y_{j+f})_{j\ge0}$ satisfy the same
shifted recursion, so $y_f=y_0^Q$. Consequently
\[
 y_0=(G_0\circ\cdots\circ G_{f-1})(y_0^Q).
\]
The composite is invertible over $k(X,h)$, so clearing denominators
gives a nonzero polynomial since $Q>1$. Inverting $w$ proves
algebraicity of $1/x_0=\alpha_m(A,B)$ over $k(X)$, since $h$ is
quadratic over $k(X)$.
\end{proof}

\medskip
\noindent\textit{Examples.}
A finite prefix acts by an invertible fractional linear map over
$k(X)$ and hence does not affect algebraicity.
Suppose $p\ne2$ or $A/B\notin k$. We may place $A$ at any strictly
increasing sequence of positive positions $n_j=C\lambda^j+O(1)$,
where $C>0$ and $\lambda>1$ is real, and $B$ elsewhere.
The continued fraction is transcendental by Theorem~\ref{thm:blocks},
since eventually $L_j=1$ and
$D_j=n_{j+1}-n_j-1\sim C(\lambda-1)\lambda^j$.

The distinction between single letters and blocks matters in
characteristic two. Take $A=cB$ with $c\in k\setminus\{0,1\}$.
{\ifcomparison\color{red}\fi
If $k$ is finite, the word with $A$ at the powers of two gives an
algebraic continued fraction by Corollary~\ref{coro:specialization}.
Over any field of characteristic two, replacing each $A$ by two
consecutive copies of $A$, without changing the intervening runs
of $B$, gives a transcendental continued fraction by
Theorem~\ref{thm:blocks}: after a finite prefix the blocks have
$L_j=2$ and $D_j=2^j-1$ for $j\ge1$.}
\end{revision}

\section*{Acknowledgement}
The authors would like to thank Alain Lasjaunias, Yann Bugeaud and Jean-Paul 
Allouche for helpful suggestions. The first author is supported by the National Natural
Science Foundation of China grant 12471004.

\end{document}